\documentclass[11pt,a4paper,twoside]{article}

\usepackage[T1]{fontenc}
\usepackage[utf8]{inputenc}
\usepackage{lmodern}
\usepackage{microtype}
\usepackage[a4paper,margin=30mm,headheight=14pt]{geometry}
\usepackage{amsmath,amssymb,amsthm,mathtools}
\usepackage{enumitem,booktabs,longtable,array,tikz-cd}
\usepackage{fancyhdr}
\usepackage{xcolor}
\usepackage[colorlinks=true,linkcolor=blue!55!black,citecolor=blue!55!black,
            urlcolor=blue!55!black]{hyperref}

\newcommand{\ZZ}{\mathbb Z}
\newcommand{\QQ}{\mathbb Q}

\newcommand{\FF}{\mathbb F}
\newcommand{\Aut}{\operatorname{Aut}}

\newcommand{\Kum}{\operatorname{Kum}}
\newcommand{\id}{\operatorname{id}}

\newcommand{\supp}{\mathsf{supp}}

\theoremstyle{plain}
\newtheorem{theorem}{Theorem}[section]
\newtheorem{proposition}[theorem]{Proposition}
\newtheorem{lemma}[theorem]{Lemma}
\newtheorem{corollary}[theorem]{Corollary}
\theoremstyle{definition}

\theoremstyle{remark}

\numberwithin{equation}{section}

\title{Non-maximality of brane involutions
on hyper-K\"ahler manifolds of generalized Kummer type}
\author{Simone Billi, Lie Fu, Annalisa Grossi}
\date{}

\begin{document}

\maketitle

\begin{abstract}
We prove that there exist no maximal real structures or maximal holomorphic anti-symplectic involutions on compact hyper-K\"ahler manifolds of generalized Kummer type. 
\end{abstract}

\renewcommand{\thefootnote}{}
\null\footnotetext{L.F.\ is supported by the University of Strasbourg Institute for Advanced Study (USIAS), by the Institut Universitaire de France (IUF), by the Agence Nationale de la Recherche (ANR) under project ANR-24-CE40-4098.
A.G. is a member and S.B. was member of the INdAM group GNSAGA, and they were partially supported by GNSAGA.
}
\renewcommand{\thefootnote}{\arabic{footnote}} 


\section{Introduction}
Let $X$ be a compact complex manifold equipped with a holomorphic or
anti-holomorphic involution $\sigma$ and let $X^\sigma$ be the fixed locus.
Recall the Smith inequality (see \cite{Bredon}):
\begin{equation}\label{eq:smith}
 b_*(X^\sigma,\FF_2)\leq b_*(X,\FF_2),
\end{equation}
where $b_*(-,\FF_2)=\sum_i\dim_{\FF_2}H^i(-,\FF_2)$ denotes the \textit{total $\FF_2$-Betti number}. We say that $\sigma$ is
\emph{maximal} if equality holds in \eqref{eq:smith}. 
This notion is of special interest in real algebraic geometry: when $\sigma$ is a real structure (i.e.~an anti-holomorphic involution) on a complex manifold $X$, the maximality of $\sigma$ is equivalent to saying that the real variety $(X, \sigma)$ is maximal; see \cite{Degtyarev-Kharlamov-Survey} for an overview.

Let $X$ be a compact hyper-K\"ahler manifold (see \cite{Beauville, HuyInventiones}). Following \cite{Kapustin-Witten_GeometricLanglands}, an involution on $X$ is called a \textit{brane involution} if it is holomorphic or anti-holomorphic. Brane involutions are divided into the following types according to their behavior with respect to the quaternion of complex structures on $X$: 
\begin{itemize}
    \item (BBB)-type, if it is holomorphic and \textit{symplectic}, that is, it acts as $\id$  on $H^{2,0}(X)$.
    \item (BAA)-type, if it is holomorphic and \textit{anti-symplectic}, that is, it acts as $-\id$  on $H^{2,0}(X)$.
    \item (ABA) or (AAB)-type, if it is \textit{anti-holomorphic}, that is $\sigma$ takes the complex structure $I$ on $X$ to $-I$.
\end{itemize}
See also \cite{FrancoJardimMenet} and \cite[Section 1.3]{Billi-Fu-Grossi-Kharlamov:in_search_of_maximal_branes} for more details. Changing the complex structures via hyper-K\"ahler rotations along twistor lines allows to view a (BAA)-type brane involution as an (ABA)-type or (AAB)-type brane involution, and vice versa. 

There exist maximal (BAA), (ABA) and (AAB) brane involutions on K3 surfaces and they are  classified in \cite{Kharlamov-K3-76}. In our previous work \cite{Billi-Fu-Grossi-Kharlamov:in_search_of_maximal_branes}, we proved that there is \textit{no} maximal brane involutions of type (BAA), (ABA) and (AAB) on compact hyper-K\"ahler manifolds of $\mathrm{K3}^{[n]}$-type (for $n\geq 2$), and we asked in \cite[Question 8.4]{Billi-Fu-Grossi-Kharlamov:in_search_of_maximal_branes} if this non-maximal phenomenon happens for compact hyper-K\"ahler manifolds in general. In the present work, we continue this line of investigation by studying the \textit{generalized Kummer-type} hyper-K\"ahler manifolds. Our main result is the following:

\begin{theorem}\label{thm:main}
	A compact hyper-K\"ahler manifold of generalized Kummer type of dimension $>2$ admits \textit{no}
	maximal real structures, nor maximal holomorphic anti-symplectic involutions. 
\end{theorem}

The key observation of our proof is the fact that maximal brane involutions must commute with all \textit{canonical automorphisms}, i.e.~elements in $\Aut_0$ (see Section \ref{subsec:Aut0}).

\medskip
\noindent\textbf{AI disclosure.}
The case of $\Kum_n$-type with $n$ even is accomplished without the use of AI.
The only obstruction for odd $n$ was in establishing Proposition \ref{prop:FaithfulOnMiddleCohomology} (whose proof in the even case is easy as explained in the footnote), for which we have benefited from interactions with ChatGPT 6.3 Astra. 
\medskip

\noindent\textbf{Acknowledgment.}
We want to thank Viatcheslav Kharlamov for helpful discussions, in particular, for an elegant geometric argument showing the non-maximality of the generalized Kummer fourfold associated to a maximal real abelian surface.

Partial results of this work were presented in September 2026 at the conference \textit{Perspectives in Real Algebraic Geometry} in Lyon on the occasion of Itenberg's sixtieth birthday, as well as in October 2026 in the workshop \textit{Cubic Fourfolds, Gushel-Mukai Fourfolds, and Hyperkahler Manifolds} in ICERM; we thank the participants for their inspiring questions.

In the final stage of the preparation of the paper, Rares R\u asdeaconu informed us that he can also prove Theorem \ref{thm:main}, together with other results. Our works are independent.

\section{Preliminaries}\label{subsec:Aut0}

Our basic tool towards non-maximality is the following necessary condition (see \cite[Proposition 2.1]{Billi-Fu-Grossi-Kharlamov:in_search_of_maximal_branes}):

\begin{proposition}
\label{prop:MaxImpliesTrivial}
	Let $X$ be a compact manifold with an involution $\sigma$.  If
	$\sigma$ is maximal, then $\sigma$ acts trivially on $H^k(X,\FF_2)$ for any $k$.
\end{proposition}
Another key ingredient in our proof is the use of \textit{canonical automorphisms} on generalized Kummer-type varieties. For a compact hyper-K\"ahler manifold $X$, define
\[
\Aut_0(X)\coloneqq
\ker\left(\Aut(X)\longrightarrow
\mathsf{O}(H^2(X,\ZZ))\right).
\]
Hassett--Tschinkel \cite[Theorem~2.1]{Hassett_Tschinkel_Hodge_conjecture} proved that $\Aut_0(X)$ is a deformation invariant, that is, when $X$ deforms in a family of compact hyper-K\"ahler manifolds, $\Aut_0$ of the members in the family form a local system of finite groups.

To compute $\Aut_0$ of $\Kum_n$-type varieties ($n\geq 2$), recall the $n$-th \textit{generalized Kummer varieties} associated with abelian surfaces, originally constructed by Beauville \cite{Beauville}:
\[
K_{n}(A)\coloneqq s^{-1}(O_A)\subset A^{[n+1]},
\]
where $A$ is an abelian surface, $A^{[n+1]}$ is its Hilbert scheme of
length-$(n+1)$ subschemes, and
$s\colon A^{[n+1]}\to A$ is the morphism of summation of the support.
By Boissi\`ere--Niper-Wißkirchen--Sarti \cite[Theorem~3 and Corollary~5]{EnriquesBNS},
\[
\Aut_0(K_{n}(A))
=A[n+1]\rtimes\langle\iota\rangle,
\]
where for any $a\in A[n+1]$, it induces an automorphism of $K_n(A)$ by translation by $a$, and $\iota$ is the involution on $K_n(A)$ induced by $-1$ on $A$. Consequently, for any $\Kum_n$-type hyper-K\"ahler manifold $X$,
\[
\Aut_0(X)\simeq
(\ZZ/(n+1)\ZZ)^4\rtimes\langle\iota\rangle,
\]
where $\iota$ acts on $(\ZZ/(n+1)\ZZ)^4$ by the inversion.

\section{Commutation with $\Aut_0$}

\begin{proposition}
\label{prop:FaithfulOnMiddleCohomology}
    Let $X$ be a hyper-K\"ahler manifold of $\Kum_n$-type with $n\geq 2$. Then $\Aut_0(X)$ acts faithfully on $H^{2n}(X,\FF_2)$.
\end{proposition}
\begin{proof}
    By the Hassett--Tschinkel theorem recalled in Section \ref{subsec:Aut0}, the assertion is a topological property, hence it suffices to prove it for $X=K_n(A)$, the generalized Kummer variety associated with an abelian surface $A$, which is the product of two elliptic curves $A=E_1\times E_2$. 

    For any $\tau\in A[n+1]$, consider the Brian{\c c}on variety: 
    \[B_{\tau}\coloneqq \{\xi\in K_n(A)~|~ \supp(\xi)=\{\tau\}\,\},\]
    which is irreducible of dimension $n$ by \cite{Briancon77}. 
    We claim that their cohomology classes $\{[B_\tau]\}_{\tau\in A[n+1]}$ are pairwise distinct\footnote{Note that if $n$ is even, this follows directly from the intersection number computation in Ellingsrud--Str{\o}mme \cite{EllingsrudStromme} (see \cite[Eq. (8.3)]{Floccari_Fu_Hodge_2026}): $(B_{\tau}\cdot B_{\tau'})=(-1)^{n}(n+1)\delta_{\tau, \tau'}$.} in $H^{2n}(X,\FF_2)$. 
    Restricting \cite[Lemma 3.1(ii)]{Floccari_Fu_Hodge-II_2026} to $X$, we get
    \[\sum_{\tau\in A[n+1]}[B_{\tau}]=(-1)^n(n+1)c_n(\mathcal{O}_A^{[n+1]}|_X) \text{ in } H^{2n}(X, \QQ)\]
    For any $t\in E_2[n+1]$, denote the curve $C_{t}\coloneqq E_1\times \{t\}\subset A$. Consider the locus of $\xi\in K_n(A)$ scheme-theoretically supported on $C_t$:
    \[P_t\coloneqq C_t^{(n+1)}\cap X=\{\xi\in C_t^{(n+1)}~|~ \xi\sim (n+1)[O]\}.\]
    where $\sim$ stands for the linear equivalence relation on $C_t\simeq E_1$, and $O$ is the origin of the elliptic curve. Hence $P_t\simeq \mathbb{P}^{n}$ is the linear system associated to the line bundle $\mathcal L\coloneqq\mathcal{O}_{C_t}((n+1)[O])$. 
    By definition, $$\mathcal{O}_A^{[n+1]}|_{P_t}\simeq p_*\mathcal{O}_D,$$ where $p\colon C_t\times P_t\to P_t$ is the projection and $D\subset C_t\times P_t$ is the universal effective divisor. 
    By the short exact sequence defining $D$
    \[0\to \mathcal{L}^\vee\boxtimes \mathcal{O}_{P_t}(-1) \to \mathcal{O}_{C_t\times P_t}\to \mathcal{O}_D\to 0,\]
    we have the following equality in $K_0(P_t)$:
    \[
    \begin{split}
        [p_*\mathcal{O}_D]&=[\mathbf{R}p_*\mathcal{O}_{C_t\times P_t}]-[\mathbf{R}p_*(\mathcal{L}^\vee\boxtimes \mathcal{O}_{P_t}(-1))]\\
        &=\chi(C_t, \mathcal{O}_{C_t})[\mathcal{O}_{P_t}]-\chi(C_t, \mathcal{L}^\vee)[\mathcal{O}_{P_t}(-1)]\\
        &=(n+1)[\mathcal{O}_{P_t}(-1)].
    \end{split}
    \]
    Hence
    \begin{equation}
        \int_{P_t}c_n(\mathcal{O}_A^{[n+1]}|_X)=\int_{P_t} c_n(p_*\mathcal{O}_D)=\int_{P_t}c_n(\mathcal{O}_{P_t}(-1)^{\oplus n+1})=(-1)^n(n+1).
    \end{equation}
    Therefore,
    \[\sum_{\tau\in A[n+1]}(B_{\tau}\cdot P_t)=(n+1)^2.\]
    Writing $\tau=(t_1, t_2)\in E_1[n+1]\times E_2[n+1]$. Then clearly, $(B_{(t_1, t_2)}\cdot P_{t})=0$ if $t_2\neq t$, and $B_{(t_1, t)}\cdot P_{t}$ is independent of $t_1$, hence $(B_{(t_1, t)}\cdot P_{t})=1$. Therefore, for $\tau$ and $\tau'$ with different second coordinate, the classes of $B_{\tau}$ and $B_{\tau'}$ are distinguished by the classes $\{P_{t}\}_{t\in E_2[n+1]}$. A similar proof can be applied for $\tau$ and $\tau'$ with different first coordinates. The claim that $\{[B_\tau]\}_{\tau\in A[n+1]}$ are pairwise distinct is proved.

   Now recall in Section \ref{subsec:Aut0} that the action of $\Aut_0(X)=A[n+1]\rtimes \langle\iota \rangle$ on $X=K_n(A)$ gives its action on these Brian{\c c}on varieties as follows:
    \[a(B_{\tau})=B_{\tau+a} \text{ for any } a\in A[n+1], \quad \text{ and}\quad  \iota(B_\tau)=B_{-\tau}.\]
    Since their classes in $H^{2n}(X,\FF_2)$ are pairwise distinct, $\Aut_0(X)$ acts faithfully.
\end{proof}

\begin{corollary}
\label{cor:CommutationWithAut0}
 Let $X$ be a hyper-K\"ahler manifold of $\Kum_n$-type with $n\geq 2$. 
    Let $\sigma$ be a holomorphic or anti-holomorphic involution on $X$. If $\sigma$ acts trivially on the middle cohomology $H^{2n}(X,\FF_2)$, then $\sigma$ commutes with any element in $\Aut_0(X)$.
\end{corollary}
\begin{proof}
For any $f\in \Aut_0(X)$, $\sigma\circ f\circ \sigma$ is again holomorphic, and is in $\Aut_0(X)$. But $f$ and $\sigma\circ f\circ \sigma$ have the same action on $H^{2n}(X,\FF_2)$. By Proposition~\ref{prop:FaithfulOnMiddleCohomology}, $f=\sigma\circ f\circ \sigma$, that is, $f$ commutes with $\sigma$.
\end{proof}

\subsection{Topological consequence}
Let $A$ be an abelian surface, let $n\geq 2$ be an integer, and let $K=K_n(A)$ be the generalized Kummer variety associated with $A$. 
Denote by $\Gamma\coloneqq A[n+1]\subset \Aut_0(K)$, which acts on $K$ by translation. Let $A^{[n+1]}$ be the Hilbert scheme of $n+1$ points on $A$. We have the cartesian square:
    \[
\begin{tikzcd}
K\times A \arrow[r,"\pi"] \arrow[d,"\operatorname{pr}_2"'] \arrow[dr,phantom,"\lrcorner",very near start]& A^{[n+1]} \arrow[d,"s"] \\
A \arrow[r,"{\times(n+1)}"'] & A
\end{tikzcd}
\]
where $\pi(\xi, a)\coloneqq t_a(\xi)$, the bottom arrow is the multiplication-by-$(n+1)$ map and the right vertical arrow is the composition of the Hilbert--Chow morphism and the summation map. The two horizontal maps are finite \'etale Galois coverings with Galois group $\Gamma$. 

Recall the \textit{symmetrizing} map in \cite{Beauville}:
\[\mu\colon H^2(A, \ZZ)\to H^2(A^{[n+1]}, \ZZ),\]
which sends the first Chern class of a topological line bundle $L$ to the first Chern class of the pull-back of $L^{(n+1)}$ on $A^{(n+1)}$ via the Hilbert--Chow map. Here  $L^{(n+1)}$ is the descent of the line bundle $L^{\boxtimes (n+1)}$ on $A^{n+1}$.
Denote by $i\colon K\hookrightarrow A^{[n+1]}$ the closed immersion and $\mu_K\coloneqq i^*\circ \mu\colon H^2(A, \ZZ)\to H^2(K, \ZZ)$.

\begin{lemma}
\label{lemma:Computation}
    For any $\alpha\in H^2(A,\ZZ)$, we have the following identity on $H^2(K\times A, \ZZ)$:
    \[\pi^*\mu(\alpha)=(n+1)(1_K\times \alpha)+\mu_K(\alpha)\times 1_A,\]
    where $1_K\in H^0(K,\mathbb{Z})$ and $1_A\in H^0(A,\mathbb{Z})$ denote the fundamental classes of $K$ and $A$ respectively.
\end{lemma}
\begin{proof}
    Using the Künneth formula it suffices to check the equality restricted to fibers $K\times \{O_A\}$ and $\{\xi\}\times A$, where $\xi\in K$ corresponds to a reduced subscheme. The computation is straightforward.
\end{proof}
\begin{proposition}
\label{prop:InvariantPart}
    Let $g$ be a $\mathcal{C}^\infty$ involution on $K$. Assume that $g$ commutes with $\Gamma$. Then the following map is injective:
    \begin{align*}
        \phi\colon H^2(A, \QQ)&\to H^2(K, \QQ)\\
        \alpha &\mapsto (1+g^*)\mu_K(\alpha).
    \end{align*}
In particular, $\dim(H^2(K, \QQ)^g)\geq 6$.
\end{proposition}
\begin{proof}
Since $g$ commutes with $\Gamma$, the involution $g\times \id_A$ on $K\times A$ descends along the \'etale covering $\pi$ to a $\mathcal{C}^\infty$ involution $\bar{g}$ on $A^{[n+1]}$. If the map $\phi$ is not injective, there exists a \textit{primitive integral} element $\alpha\in H^2(A, \ZZ)$ such that 
\begin{equation}\label{eqn:Anti-onK}
    g^*\mu_K(\alpha)=-\mu_K(\alpha).
\end{equation}
Therefore, we get:
\[
\begin{split}
    &\pi^*((1+\bar{g}^*)(\mu(\alpha))\\
    =&(1+(g\times \id_A)^*)(\pi^*\mu(\alpha))\\
    =&(1+(g\times \id_A)^*)((n+1)(1_K\times \alpha)+\mu_K(\alpha)\times 1_A)\\
    =&2(n+1)(1_K\times \alpha)\\
    =&\pi^*s^*\left(\frac{2\alpha}{n+1}\right),
\end{split}
\]
where the second equality uses Lemma \ref{lemma:Computation}, the third equality uses \eqref{eqn:Anti-onK} and the last equality uses the above commutative diagram with the fact that the pullback of multiplication by \((n+1)\) acts as multiplication by \((n+1)^2\) on \(H^2(A,\mathbb{Z})\). 
Consequently, since $\pi^*$ is injective, it yields:
\[s^*\left(\frac{2\alpha}{n+1}\right)=(1+\bar{g}^*)(\mu(\alpha)).\]
The right-hand side is an integral class, so is the left-hand side. But $s^*\colon H^2(A, \ZZ)\to H^2(A^{[n+1]}, \ZZ)$ is a primitive embedding: $s^*$ is the composition $$H^2(A, \ZZ)\xrightarrow{\Sigma^*} H^2(A^{(n+1)}, \ZZ)\xrightarrow{\rho^*} H^2(A^{[n+1]},\ZZ),$$ 
where $\Sigma\colon A^{(n+1)}\to A$  the summation map and $\rho\colon A^{[n+1]}\to A^{(n+1)}$ is the Hilbert--Chow morphism. On one hand, $\Sigma^*$ is a primitive embedding since $\Sigma$ has a section $A\hookrightarrow A^{(n+1)}$ sending $x$ to $[x]+n[O_A]$. On the other hand, $\rho^*$ is a primitive embedding, since fibers of $\rho$ are cellular, they have torsion-free cohomology concentrated in even degrees, therefore by the Leray spectral sequence the cokernel of $\rho^*$ is a subgroup of $H^0(A^{(n+1)}, \mathbf{R}^2\rho_*\ZZ)$ which is torsion free.

Since $s^*$ is a primitive embedding, it detects integrality. Hence $\frac{2\alpha}{n+1}\in H^2(A, \ZZ)$. This is absurd since $n+1>2$ and $\alpha$ is primitive.
\end{proof}

\section{Proof of the main theorem}

\begin{proof}[Proof of Theorem \ref{thm:main}]
Let $\sigma$ be a maximal brane involution on $X$, then $\sigma$ acts trivially on $H^{2n}(X, \FF_2)$ by Proposition \ref{prop:MaxImpliesTrivial}. By Corollary \ref{cor:CommutationWithAut0}, $\sigma$ commutes with elements in $\Aut_0(X)$.

    \textbf{Case 1.} If $\sigma$ is a maximal holomorphic anti-symplectic involution on $X$, 
    choose a deformation from $X$ to $K_n(A)$, the Ehresmann theorem gives a diffeomorphism $f\colon X\to K_n(A)$, and by Hassett--Tschinkel \cite{Hassett_Tschinkel_Hodge_conjecture},  we have $f\circ \Aut_0(X)\circ f^{-1}=\Aut_0(K_n(A))$. Then $g\coloneqq f\circ \sigma \circ f^{-1}$ is a $\mathcal{C}^\infty$ involution on $K_n(A)$ that commutes with $\Aut_0(K_n(A))$ and in particular with $\Gamma=A[n+1]$. By Proposition \ref{prop:InvariantPart}, $\dim(H^2(K_n(A), \QQ)^g)\geq 6$. Hence $\dim(H^2(X, \QQ)^\sigma)\geq 6$. Since $b_2(X)=7$, the anti-invariant part has dimension $\leq 1$. But this contradicts with the anti-symplectic assumption as $\sigma$ acts as $-\id$ on the transcendental cohomology of $X$, which has dimension $\geq 2$.

    \textbf{Case 2.} If $\sigma$ is a maximal anti-holomorphic involution (i.e.~a real structure) on $X$, then up to changing the complex structure via a hyper-K\"ahler rotation on $X$, $\sigma$ becomes holomorphic and anti-symplectic with exactly the same fixed locus (see \cite[Proposition 4.1]{Billi-Fu-Grossi-Kharlamov:in_search_of_maximal_branes}). We can conclude by the previous case. 
\end{proof}

\newcommand{\etalchar}[1]{$^{#1}$}

\bibliographystyle{alpha} 
\bibliography{main} 

@article{Hassett_Tschinkel_Hodge_conjecture,
author = {Hassett, Brendan and Tschinkel, Yuri},
title = {Hodge theory and {L}agrangian planes on generalized {K}ummer fourfolds.},
journal = {Moscow Mathematical Journal.},
volume = {13},
number = {1},
pages = {33-56},
year = {2013}
}

@article {HuyInventiones,
    AUTHOR = {Huybrechts, Daniel},
     TITLE = {Compact hyper-{K}\"ahler manifolds: basic results},
   JOURNAL = {Invent. Math.},
  FJOURNAL = {Inventiones Mathematicae},
    VOLUME = {135},
      YEAR = {1999},
    NUMBER = {1},
     PAGES = {63--113},
      ISSN = {0020-9910},
   MRCLASS = {32J27 (14J40 32G20 32Q15 53C26)},
  MRNUMBER = {1664696},
MRREVIEWER = {I. Dolgachev},
       URL = {https://doi.org/10.1007/s002220050280},
}

@article{Billi-Fu-Grossi-Kharlamov:in_search_of_maximal_branes,
  title={On maximality of involutions of hyper-{Kä}hler manifolds and punctual Hilbert schemes of surfaces},
  author={Billi, Simone and Fu, Lie and Grossi, Annalisa and Kharlamov, Viatcheslav},
  journal={arXiv preprint arXiv:2509.17939},
  year={2025}
}

@Article{Beauville,
  author     = {Beauville, Arnaud},
  title      = {Vari\'et\'es {K}\"ahleriennes dont la premi\`ere classe de {C}hern est nulle},
  journal    = {J. Differential Geom.},
  year       = {1983},
  volume     = {18},
  number     = {4},
  pages      = {755--782 (1984)},
  fjournal   = {Journal of Differential Geometry},
  issn       = {0022-040X},
  mrclass    = {32J25 (14J15 32C10 32G13 53C55)},
  mrnumber   = {730926},
  mrreviewer = {N. J. Hitchin},
  url        = {http://projecteuclid.org.docelec.univ-lyon1.fr/euclid.jdg/1214438181},
}

@Article{EnriquesBNS,
  author     = {Boissi\`ere, Samuel and Nieper-Wi{\ss}kirchen, Marc and Sarti, Alessandra},
  title      = {Higher dimensional {E}nriques varieties and automorphisms of generalized {K}ummer varieties},
  journal    = {J. Math. Pures Appl. (9)},
  year       = {2011},
  volume     = {95},
  number     = {5},
  pages      = {553--563},
  fjournal   = {Journal de Math\'ematiques Pures et Appliqu\'ees. Neuvi\`eme S\'erie},
  issn       = {0021-7824},
  mrclass    = {14J50 (14L30)},
  mrnumber   = {2786223},
  mrreviewer = {Stefan Schr\"oer},
  url        = {https://doi-org.docelec.univ-lyon1.fr/10.1016/j.matpur.2010.12.003},
}

@article {FrancoJardimMenet,
	AUTHOR = {Franco, Emilio and Jardim, Marcos and Menet, Gr\'{e}goire},
	TITLE = {Brane involutions on irreducible holomorphic symplectic
	manifolds},
	JOURNAL = {Kyoto J. Math.},
	FJOURNAL = {Kyoto Journal of Mathematics},
	VOLUME = {59},
	YEAR = {2019},
	NUMBER = {1},
	PAGES = {195--235},
	ISSN = {2156-2261},
	MRCLASS = {14J50 (14J28 14J33)},
	MRNUMBER = {3934628},
	MRREVIEWER = {Luca Schaffler},
	DOI = {10.1215/21562261-2018-0009},
	URL = {https://doi-org.ru.idm.oclc.org/10.1215/21562261-2018-0009},
}

@article{EllingsrudStromme,
  author = {Ellingsrud, Geir and Str{\o}mme, Stein Arild},
  title = {An intersection number for the punctual {H}ilbert scheme of a surface},
  journal = {Trans. Amer. Math. Soc.},
  fjournal = {Transactions of the American Mathematical Society},
  volume = {350},
  year = {1998},
  number = {6},
  pages = {2547--2552},
  issn = {0002-9947,1088-6850},
  mrclass = {14C17 (14C05)},
  mrnumber = {1432198},
  mrreviewer = {Bruce\ Hunt},
  doi = {10.1090/S0002-9947-98-01972-2},
  url = {https://doi-org.scd-rproxy.u-strasbg.fr/10.1090/S0002-9947-98-01972-2},
}

@article {Kharlamov-K3-76,
	AUTHOR = {Kharlamov, V.},
	TITLE = {Topological types of nonsingular surfaces of degree {$4$} in
	{${\bf R}P^{3}$}},
	JOURNAL = {Funkcional. Anal. i Prilo\v{z}en.},
	FJOURNAL = {Akademija Nauk SSSR. Funkcional\cprime nyi Analiz i ego Prilo\v{z}enija},
	VOLUME = {10},
	YEAR = {1976},
	NUMBER = {4},
	PAGES = {55--68},
	ISSN = {0374-1990},
	MRCLASS = {14J99},
	MRNUMBER = {0450288},
	MRREVIEWER = {A. H. Wallace},
}

@book {Bredon,
    AUTHOR = {Bredon, Glen E.},
     TITLE = {Introduction to compact transformation groups},
    SERIES = {Pure and Applied Mathematics},
    VOLUME = {Vol. 46},
 PUBLISHER = {Academic Press, New York-London},
      YEAR = {1972},
     PAGES = {xiii+459},
   MRCLASS = {57E15},
  MRNUMBER = {413144},
}

@article {Degtyarev-Kharlamov-Survey,
    AUTHOR = {Degtyarev, A. I. and Kharlamov, V. M.},
     TITLE = {Topological properties of real algebraic varieties:
              {R}okhlin's way},
   JOURNAL = {Uspekhi Mat. Nauk},
  FJOURNAL = {Uspekhi Matematicheskikh Nauk},
    VOLUME = {55},
      YEAR = {2000},
    NUMBER = {4(334)},
     PAGES = {129--212},
      ISSN = {0042-1316,2305-2872},
   MRCLASS = {14P25 (57R19)},
  MRNUMBER = {1786731},
MRREVIEWER = {Eugenii\ Shustin},
       DOI = {10.1070/rm2000v055n04ABEH000315},
       URL = {https://doi.org/10.1070/rm2000v055n04ABEH000315},
}

@article{Floccari_Fu_Hodge_2026,
      title={{On the Hodge conjecture for hyper-K\"ahler varieties of generalized Kummer type of dimension divisible by four}}, 
      author={Salvatore Floccari and Lie Fu},
      year={2026},
      journal={preprint, arXiv:2610.31740},
      url={https://arxiv.org/abs/2610.31740}, 
}

@article{Floccari_Fu_Hodge-II_2026,
      title={{On the Hodge conjecture for hyper-K\"ahler varieties of generalized Kummer type of dimension not divisible by four}}, 
      author={Salvatore Floccari and Lie Fu},
      year={2026},
      journal={preprint, arXiv:2612.14964},
      url={https://arxiv.org/abs/2612.14964}, 
}

@article{Briancon77,
  title = {Description de $\mathrm{Hilb}^n\mathbb{C}\{x,y\}$},
  author = {Brian\c{c}on, Jo{ë}l},
  journal = {Invent. Math.},
  volume = {41},
  pages = {45--89},
  year = {1977},
}

@article{Kapustin-Witten_GeometricLanglands,
  author = {Kapustin, Anton and Witten, Edward},
  title = {Electric-magnetic duality and the geometric {L}anglands program},
  journal = {Commun. Number Theory Phys.},
  fjournal = {Communications in Number Theory and Physics},
  volume = {1},
  year = {2007},
  number = {1},
  pages = {1--236},
  issn = {1931-4523,1931-4531},
  mrclass = {14D21 (22E46 32G13 81T45 81T60)},
  mrnumber = {2306566},
  mrreviewer = {Siye\ Wu},
  doi = {10.4310/CNTP.2007.v1.n1.a1},
  url = {https://doi.org/10.4310/CNTP.2007.v1.n1.a1},
}

\medskip \medskip

\noindent Simone Billi\\
\noindent{Fakultät für Mathematik und Informatik, Universität des Saarlandes, Campus E2.4, 66123
Saarbrücken, Germany}\\
\medskip \noindent{\texttt{billi@math.uni-sb.de}}

\noindent Lie Fu\\
\noindent{Universit\'e de Strasbourg, Institut de recherche mathématique avancée (IRMA), and Institut Universitaire de France (IUF)  } \\
\medskip \noindent{\texttt{lie.fu@math.unistra.fr}}

\noindent Annalisa Grossi\\
\noindent {University of Trento, Department of Mathematics. Via Sommarive 14, 38123, Povo (TN), Italy}\\
\medskip \noindent{\texttt{annalisa.grossi@unitn.it}}

\end{document}